\documentclass[11pt]{article}
\usepackage[T1]{fontenc}
\usepackage{lmodern}
\usepackage{amsmath,amssymb,cite,graphicx}
\usepackage[a4paper,textwidth=16cm,textheight=24.65cm,centering]{geometry}
\usepackage{tikz,needspace,placeins}
\tikzset{diagram/.style={x=1cm,y=1cm,font=\small,thin,line cap=round,line join=round},
  dot/.style={circle,fill=black,inner sep=1.45pt},route/.style={line width=.9pt},
  bound/.style={densely dashed,line width=.5pt}}
\usepackage[hidelinks]{hyperref}
\hypersetup{
  pdftitle={Deleting trees in k-edge-connected graphs},
  pdfauthor={Peichao Wei},
  pdfkeywords={edge-connectivity, tree, minimum degree, fragment}
}
\renewcommand{\baselinestretch}{1.035}
\AtBeginDocument{%
  \setlength{\topsep}{5pt plus 2pt minus 2pt}%
  \lefthyphenmin=3\relax\righthyphenmin=3\relax
  \setlength{\abovedisplayskip}{7pt plus 2pt minus 2pt}%
  \setlength{\belowdisplayskip}{7pt plus 2pt minus 2pt}%
  \setlength{\belowdisplayshortskip}{5pt plus 2pt minus 2pt}%
}
\newtheorem{known}{Theorem}

\newtheorem{theorem}{Theorem}[section]
\newtheorem{lemma}{Lemma}[section]
\newtheorem{claim}{Claim}[section]
\newtheorem{conjecture}{Conjecture}[section]
\numberwithin{equation}{section}
\newenvironment{proof}[1][Proof]{\par\noindent\textbf{#1.}\enspace\ignorespaces}
  {\unskip\nobreak\hfill\rule{0.55em}{0.55em}\par\smallskip}

\newcommand{\cT}{\mathcal T}

\title{Deleting trees in $k$-edge-connected graphs}
\author{Peichao Wei\thanks{E-mail: \href{mailto:wei229090@163.com}{wei229090@163.com}.
Supported by the Postgraduate Research and Practice Innovation Program
of Jiangsu Province (grant 26CXJH3076).}\\[3pt]
  \small School of Mathematical Sciences, Nanjing Normal University, Nanjing 210023, China}
\date{}

\begin{document}
\maketitle
\vspace{-1.5em}

\begin{abstract}
Let $k\ge2$ and let $T$ be a tree of order $m$. We prove that every
$k$-edge-connected graph $G$ with $\delta(G)\ge k+m$ contains a subtree
$T'\cong T$ such that $G-V(T')$ is $k$-edge-connected. This proves the
case $k\ge2$ of a conjecture stated by Hasunuma~\cite{H}. For every
$v\in V(G)$, we may choose $T'$ in $G-v$. Moreover, if $\lambda(G)=k$ and $S$
is a fragment of $G$ with $d_G(u)\ge k+m$ for every $u\in S$, then
$G[S]$ contains a subtree $T'\cong T$ such that $\lambda(G-V(T'))\ge k$
and $e_G(V(T'),V(G)\setminus S)=0$. Both degree bounds are sharp.

\smallskip\noindent\textbf{Keywords:} edge-connectivity, tree, minimum degree, fragment\\
\textbf{2020 Mathematics Subject Classification:} 05C40, 05C05, 05C38
\end{abstract}

\section{Introduction}\label{sec:intro}

All graphs are finite, simple and undirected unless otherwise stated.
We follow Bondy and \mbox{Murty}~\cite{BM} for notation and terminology.
For $v\in V(G)$, let $N_G(v)$ and $d_G(v)$ denote its neighborhood
and degree, respectively. Let $\delta(G)=\min_{v\in V(G)}d_G(v)$.
For $X\subseteq V(G)$, let $d_X(v)=|N_G(v)\cap X|$, let $G[X]$ be
the subgraph induced by $X$ and let $G-X=G[V(G)\setminus X]$.
We write $G-v$ for $G-\{v\}$. A copy of a tree need not be induced.

For disjoint $X,Y\subseteq V(G)$, let $E_G(X,Y)$ be the set of edges
joining $X$ and $Y$. Let $e_G(X,Y)=|E_G(X,Y)|$ and
$\partial_G(X)=e_G(X,V(G)\setminus X)$. Parallel edges, when allowed,
are counted separately in degrees and cuts.

A \emph{cut} $(X,Y)$ is a partition of $V(G)$ into two nonempty sets.
Its size is $e_G(X,Y)$. An edge $e$ \emph{crosses} $(X,Y)$ if and only if
$e\in E_G(X,Y)$. For $|V(G)|\ge2$, the \emph{edge-connectivity}
$\lambda(G)$ is the minimum size of a cut. We call $G$
$k$-edge-connected if $\lambda(G)\ge k$. A \emph{fragment} of $G$
is either side of a minimum cut. For distinct $u,v\in V(G)$, let
$\lambda_G(u,v)$ be the minimum size of a cut separating $u$ and $v$,
that is, a cut with $u$ and $v$ in different parts.

Mader~\cite{Mader10} proved the following result for paths.

\begin{known}[Mader~\cite{Mader10}]\label{known:path}
Let $k\ge2$ and $m\ge1$. Every $k$-connected graph $G$ with
$\delta(G)\ge\lfloor3k/2\rfloor+m-1$ contains a path $P$ of order $m$
such that $G-V(P)$ is $k$-connected.
\end{known}

Liu and Ning~\cite{LN} proved Mader's conjecture~\cite{Mader10} that
Theorem~\ref{known:path} holds for all trees.

\begin{known}[Liu and Ning {\cite[Theorem~1.1]{LN}}]\label{known:LN}
Let $k\ge2$ and let $T$ be a tree of order $m\ge1$. Every $k$-connected
graph $G$ with $\delta(G)\ge\lfloor3k/2\rfloor+m-1$ contains a subtree
$T'\cong T$ such that $G-V(T')$ is $k$-connected.
\end{known}

\Needspace{3.5\baselineskip}
The next theorem follows from a result of Mader~\cite{Mader} on edge-connectivity.

\begin{known}[Mader~\cite{Mader}]\label{known:vertex}
Let $k\ge1$. Every $k$-edge-connected graph $G$ with $\delta(G)\ge k+1$
has a vertex $v$ such that $G-v$ is $k$-edge-connected.
\end{known}

\Needspace{5\baselineskip}
Hasunuma~\cite{H} stated the following extension of Theorem~\ref{known:vertex} to trees for $k\ge2$.

\begin{conjecture}[Hasunuma {\cite[Conjecture~3]{H}}]\label{conj:h}
Let $k\ge2$ and let $T$ be a tree of order $m$. Every $k$-edge-connected
graph $G$ with $\delta(G)\ge k+m$ contains a subtree $T'\cong T$ such
that $G-V(T')$ is $k$-edge-connected.
\end{conjecture}

For $k=1$, Hasunuma~\cite{H} assumes that $G$ is connected and
$\delta(G)\ge m$, and requires $G-V(T')$ to be connected and nonempty.
This follows from a result of Diwan and Tholiya~\cite{DT}.

\begin{known}[Diwan and Tholiya {\cite[Theorem~1]{DT}}]\label{known:DT}
Let $G$ be connected with $\delta(G)=m\ge1$.
For every tree $T$ of order $m$, $G$ contains a subtree $T'\cong T$
such that $G-V(T')$ is connected and nonempty.
\end{known}

A \emph{cograph} is a graph with no induced path of order four.
In the next two theorems, $[k=1]$ is $1$ if $k=1$ and $0$ otherwise,
and $K_1$ is regarded as $1$-edge-connected.

\begin{known}[Hasunuma {\cite[Theorem~13]{H}}]\label{known:cograph}
Let $k\ge1$ and let $T$ be a tree of order $m$. Every $k$-edge-connected
cograph $G$ with $\delta(G)\ge k+m-[k=1]$ contains a subtree $T'\cong T$
such that $G-V(T')$ is $k$-edge-connected.
\end{known}

Teng and Tian~\cite{TT} proved Conjecture~\ref{conj:h} for $m=2$
and obtained a linear bound for $m\ge2$.

\begin{known}[Teng and Tian {\cite[Theorem~1.4]{TT}}]\label{known:edge}
Let $k\ge1$. Every $k$-edge-connected graph $G$ with
$\delta(G)\ge k+2-[k=1]$ contains an edge $uv$ such that
$G-\{u,v\}$ is $k$-edge-connected.
\end{known}

\begin{known}[Teng and Tian {\cite[Theorem~1.5]{TT}}]\label{known:linear}
Let $k\ge2$ and let $T$ be a tree of order $m\ge2$.
Every $k$-edge-connected graph $G$ with $\delta(G)\ge\lfloor4k/3\rfloor+2m-2$
contains a subtree $T'\cong T$ such that $G-V(T')$ is $k$-edge-connected.
\end{known}

We prove the following stronger form of Conjecture~\ref{conj:h}.

\Needspace{7\baselineskip}
\begin{theorem}\label{th:trees}
Let $k\ge2$, let $T$ be a tree of order $m$ and let $G$ be a
$k$-edge-connected graph.

\par (i) If $\lambda(G)=k$ and $S$ is a fragment of $G$ with
$d_G(u)\ge k+m$ for every $u\in S$, then $G[S]$ contains a subtree
$T'\cong T$ such that $\lambda(G-V(T'))\ge k$ and
$e_G(V(T'),V(G)\setminus S)=0$.

\par (ii) If $\delta(G)\ge k+m$, then for every $v\in V(G)$ there is
a subtree $T'\cong T$ of $G-v$ such that $\lambda(G-V(T'))\ge k$.
\end{theorem}

\begin{figure}[htb]
\centering
\begin{tikzpicture}[diagram]
 \draw[fill=black!5] (0,0) ellipse (2.35 and 1.16);
 \draw[fill=black!5] (7.4,0) ellipse (2.35 and 1.16);
 \node at (-.43,0) {$G[S]\cong K_{k+m}$};
 \node at (8.00,0) {$G[S']\cong K_{k+m}$};
 \node[dot,label=left:$a$] (a) at (1.93,0) {};
 \node[dot,label=right:$w_1$] (w1) at (5.89,.68) {};
 \node[dot,label=right:$w_2$] (w2) at (5.89,.24) {};
 \node[dot,label=right:$w_k$] (wk) at (5.89,-.68) {};
 \draw[route] (a)--(w1) (a)--(w2) (a)--(wk);
 \node at (5.89,-.15) {$\vdots$};
\end{tikzpicture}
\caption{The $k$ edges between the two cliques in the example for Theorem~\ref{th:trees}(i).}
\label{fig:sharp}
\end{figure}
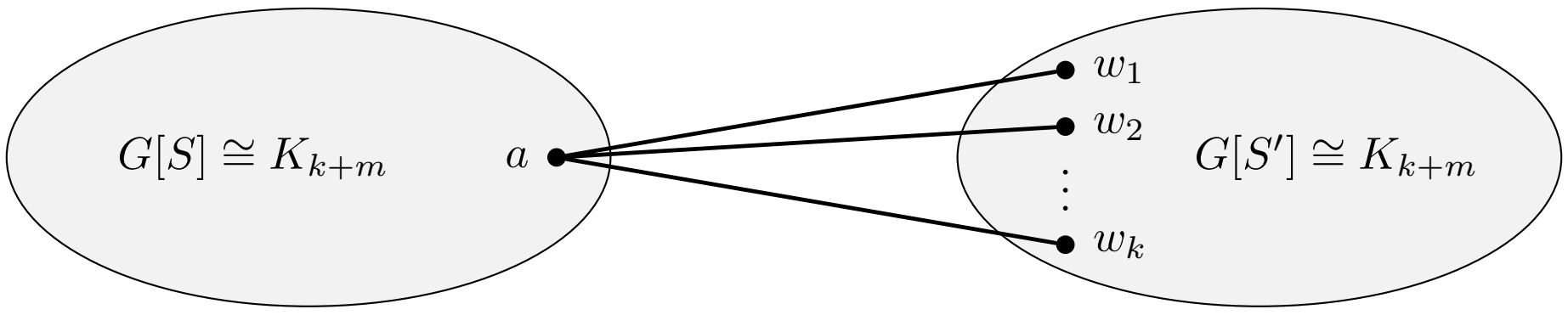

The bound $k+m$ is best possible in both parts. For (i), let $G$ consist of
two disjoint cliques on $S$ and $S'$, each of order $k+m$, together
with $k$ edges joining $a\in S$ to distinct vertices
$w_1,\ldots,w_k\in S'$ (see Figure~\ref{fig:sharp}).
Then $\lambda(G)=\partial_G(S)=k$ and $\min_{u\in S}d_G(u)=k+m-1$.
For any $X\subseteq S$ with $|X|=m$, we have $|S\setminus X|=k\ge2$.
Choose $u\in S\setminus(X\cup\{a\})$. Then
$\lambda(G-X)\le d_{G-X}(u)=k-1$.

For (ii), deleting any $m$ vertices from $K_{k+m}$ leaves $K_k$ with
$\lambda(K_k)=k-1$ (see Hasunuma~\cite{H}).

In Section~\ref{sec:preliminaries}, we prove two lemmas on edge-disjoint
paths and state a tree embedding lemma of Liu and Ning~\cite[Lemma~2.2]{LN}.
In Section~\ref{sec:proof}, we use these lemmas and an extremal choice of paths
as in Teng and Tian~\cite[Lemma~3.1]{TT} to prove Theorem~\ref{th:trees}.
\FloatBarrier

\section{Preliminaries}\label{sec:preliminaries}

Paths $P_1,\ldots,P_q$ are \emph{edge-disjoint} if
$E(P_i)\cap E(P_j)=\emptyset$ whenever $i\ne j$.
We first recall the edge version of Menger's theorem~\cite{BM}.

\begin{known}[Menger, edge version {\cite[Theorem~9.7]{BM}}]\label{known:menger}
Let $s$ and $t$ be distinct vertices of a graph $G$ in which parallel
edges are allowed. The maximum number of edge-disjoint $s,t$-paths in
$G$ equals the minimum size $\lambda_G(s,t)$ of a cut separating $s$ and $t$.
\end{known}

Let $q\ge1$ and let $x_1,\ldots,x_q$ be vertices of a graph $G$.
They need not be distinct. For $X\subseteq V(G)$, let
$\tau(X)=|\{i:1\le i\le q,\ x_i\in X\}|$.
The length of a path $P$ is $|E(P)|$. For $u,v\in V(P)$, let $P[u,v]$
be the subpath of $P$ from $u$ to $v$. We write $P[u,u]=\{u\}$.
If $uv\in E(P)$, then $P[u,v]=uv$.

\begin{lemma}\label{lem:ends}
Let $z\in V(G)$. There are $q$ edge-disjoint paths $P_1,\ldots,P_q$
in $G$ from $z$ to $x_1,\ldots,x_q$, respectively, with $P_i=\{z\}$
whenever $x_i=z$, if and only if
\begin{equation}\label{eq:menger}
 \partial_G(X)\ge\tau(X)\qquad
 \text{for every }X\subseteq V(G)\setminus\{z\}.
\end{equation}
\end{lemma}

\begin{proof}
Suppose that $P_1,\ldots,P_q$ exist. For $X\subseteq V(G)\setminus\{z\}$,
let $C=E_G(X,V(G)\setminus X)$. As $z\notin X$, we have
$E(P_i)\cap C\ne\emptyset$ whenever $x_i\in X$. Since the $P_i$ are
edge-disjoint, $\tau(X)\le\sum_{i:\,x_i\in X}|E(P_i)\cap C|\le |C|=\partial_G(X)$.

Conversely, suppose that~\eqref{eq:menger} holds. Obtain $H$ from $G$
by adding a vertex $t$ and an edge $x_it$ for each $1\le i\le q$,
allowing parallel edges. Every cut separating $z$ and $t$ has a side
$X\cup\{t\}$ with $X\subseteq V(G)\setminus\{z\}$. Its size is
$\partial_H(X\cup\{t\})=\partial_G(X)+q-\tau(X)\ge q$.
By Theorem~\ref{known:menger}, $H$ contains $q$ edge-disjoint $z,t$-paths.
They use all $q$ edges incident with $t$. Deleting $t$ gives $q$
edge-disjoint paths in $G$ from $z$ to $x_1,\ldots,x_q$, respectively.
\end{proof}

\begin{lemma}\label{lem:paths}
Let $\emptyset\ne F\subseteq V(G)$. Suppose that for some $z\in F$
there are $q$ edge-disjoint paths $P_i$ from $z$ to $x_i$ in $G$,
$1\le i\le q$. Among all such choices of $z$ and the paths, minimize
$|W|$, where $W=\bigcup_{i=1}^q V(P_i)$.
Then $|N_G(v)\cap W|\le q+1$ for every $v\in F\setminus W$.
\end{lemma}

\begin{proof}
Suppose that $v\in F\setminus W$ and $|C|\ge q+2$, where $C=N_G(v)\cap W$.
For $X\subseteq W$, let $g(X)=\tau(X)-e_G(X,W\setminus X)-|C\cap X|$.
Choose $X\subseteq W$ maximizing $g(X)$, with $X=\emptyset$ if the maximum is zero.
Since all $P_i$ lie in $G[W]$, Lemma~\ref{lem:ends} gives $g(B)\le0$
for every $B\subseteq W\setminus\{z\}$. Thus if $X\ne\emptyset$,
then $g(X)>g(\emptyset)=0$ and $z\in X$.

Let $Y=W\setminus X$ and $h=\tau(Y)+e_G(X,Y)$. Then $|C\cap Y|=|C|-q+h+g(X)\ge h+2$.
Thus $Y\ne\emptyset$. If $X=\emptyset$, then $h=q$. Otherwise $h\ge1$
since $G[W]$ is connected. For every $B\subseteq Y$, the choice of $X$ gives
$g(X\cup B)-g(X)=\tau(B)+e_G(B,X)-e_G(B,Y\setminus B)-|C\cap B|\le0$.
Thus $\partial_{G[Y\cup\{v\}]}(B)=e_G(B,Y\setminus B)+|C\cap B|\ge\tau(B)+e_G(B,X)$.

Let $I=\{i:1\le i\le q,\ x_i\in Y\}$. For $e\in E_G(X,Y)$,
let $y_e$ be the end of $e$ in $Y$. Then $h=|I|+|E_G(X,Y)|$ and,
for every $B\subseteq Y$, we have
$|\{i\in I:x_i\in B\}|=\tau(B)$ and
$|\{e\in E_G(X,Y):y_e\in B\}|=e_G(B,X)$.
By Lemma~\ref{lem:ends}, $G[Y\cup\{v\}]$ contains a family
$\mathcal P=\{R_i:i\in I\}\cup\{Q_e:e\in E_G(X,Y)\}$ of $h$
edge-disjoint paths. Each $R_i$ joins $v$ to $x_i$, and each $Q_e$
joins $v$ to $y_e$.

Choose $\mathcal P$ so that $\sum_{P\in\mathcal P}|E(P)|$ is minimum
and let $W_0=\bigcup_{P\in\mathcal P}V(P)$. For every $u\in C\cap W_0$,
there exists $P\in\mathcal P$ with $u\in V(P)$ and $P[v,u]=vu$. Otherwise,
$vu\notin\bigcup_{P\in\mathcal P}E(P)$, since every path in
$\mathcal P$ starts at $v$. Choose $P\in\mathcal P$ with $u\in V(P)$.
Replacing $P[v,u]$ by $vu$ decreases $\sum_{P\in\mathcal P}|E(P)|$,
a contradiction. Thus $|C\cap W_0|\le|\mathcal P|=h$.
Since $|C\cap Y|\ge h+2$ and $W_0\setminus W=\{v\}$,
we have $|X\cup W_0|\le |W|-2+1<|W|$.
If $X=\emptyset$, the $q$ paths $R_i$ from $v\in F$ contradict
the minimality of $|W|$. Hence $z\in X$.

\Needspace{5\baselineskip}
For each $P_i$ with $V(P_i)\cap Y\ne\emptyset$, let $u_i$ and $w_i$ be
the first and last vertices in $Y$ along $P_i$ from $z$ to $x_i$
(see Figure~\ref{fig:paths}). Let $e_i$ be the edge preceding $u_i$.
If $x_i\in X$, let $f_i$ be the edge following $w_i$.
Replace $P_i[u_i,w_i]$ by a walk through $v$. From $u_i$ follow
$Q_{e_i}$ to $v$. Then follow $Q_{f_i}$ to $w_i$ if $x_i\in X$,
or $R_i$ to $w_i=x_i$ if $x_i\in Y$.

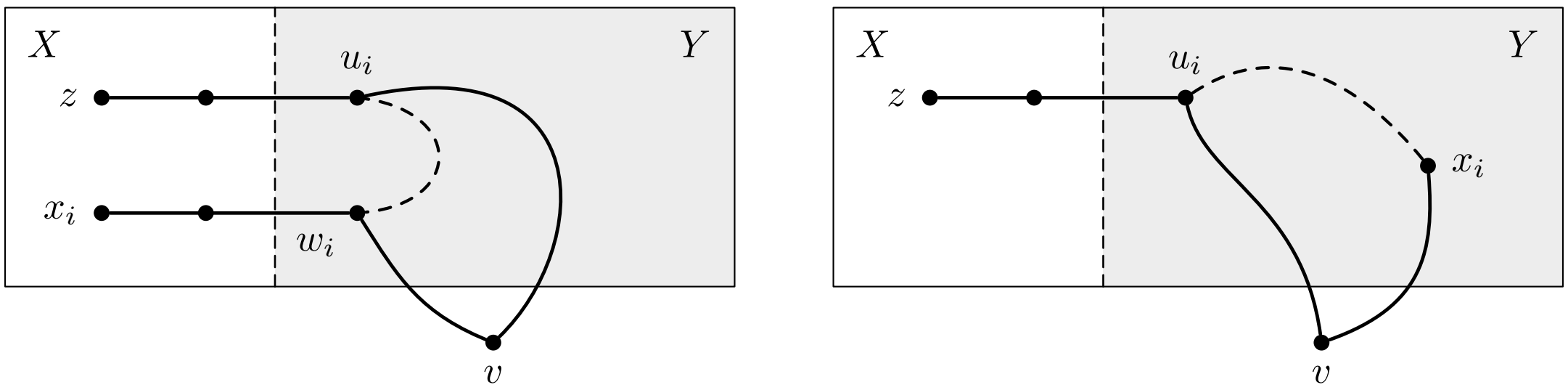
\begin{figure}[htb]
\centering
\begin{tikzpicture}[diagram]
 \foreach \shift in {0,7.55}{
  \begin{scope}[xshift=\shift cm]
   \fill[black!7] (2.46,0) rectangle (6.65,2.54);
   \draw (0,0) rectangle (6.65,2.54);
   \draw[bound] (2.46,0)--(2.46,2.54);
   \node at (.36,2.21) {$X$}; \node at (6.29,2.21) {$Y$};
   \node[dot,label=left:$z$] (z) at (.88,1.72){};
   \node[dot,label=above:$u_i$] (u) at (3.21,1.72){};
   \node[dot,label=below:$v$] (v) at (4.45,-.51){};
   \draw[route] (z)--(1.83,1.72) node[dot]{}--(u);
   \ifdim\shift cm=0cm
     \draw[route] (u).. controls (5.45,2.2) and (5.35,.36) .. (v);
   \else
     \draw[route] (u).. controls (3.38,.97) and (4.27,.78) .. (v);
   \fi
  \end{scope}
 }
 \node[dot,label=below left:$w_i$] (w1) at (3.21,.67){};
 \node[dot,label=left:$x_i$] (t1) at (.88,.67){};
 \draw[route] (t1)--(1.83,.67) node[dot]{}--(w1);
 \draw[route] (w1).. controls (3.59,.07) and (3.78,-.25) .. (4.45,-.51);
 \draw[dashed,thick] (3.21,1.72).. controls (4.19,1.62) and (4.19,.77) .. (w1);
 \node[dot,label={right:$x_i$}] (w2) at (12.97,1.1){};
 \draw[route] (w2).. controls (13.03,.32) and (12.93,-.18) .. (v);
 \draw[dashed,thick] (u).. controls (11.63,2.3) and (12.38,1.82) .. (w2);
\end{tikzpicture}
\caption{The two cases $x_i\in X$ and $x_i\in Y$ in Lemma~\ref{lem:paths}.}
\label{fig:paths}
\end{figure}

All the edges $e_i$ and $f_i$ so defined are distinct, even when $u_i=w_i$.
Thus each $Q_e$ and each $R_i$ is used at most once. Every retained
edge of a $P_i$ has an end in $X$, and all $Q_e$ and $R_i$ lie in
$G[Y\cup\{v\}]$. The resulting walks are edge-disjoint in $G[X\cup W_0]$.
Deleting closed subwalks gives the required paths, contradicting the minimality of $|W|$.
\end{proof}

The bound in Lemma~\ref{lem:paths} is best possible. Let $G=K_{q+2}$,
let $F=\{z,v\}$ and let $x_1,\ldots,x_q$ be the remaining $q$ vertices.
Every choice of paths uses the $q$ distinct ends and a vertex of $F$.
Taking $P_i=zx_i$ gives $|W|=q+1$ and $|N_G(v)\cap W|=q+1$.

An \emph{embedding} of a graph $R$ in a graph $L$ is an injection
$f:V(R)\to V(L)$ such that $f(u)f(v)\in E(L)$ whenever $uv\in E(R)$.
We use the following lemma of Liu and Ning~\cite{LN} to find a second copy of $T$.

\begin{lemma}[Liu and Ning {\cite[Lemma~2.2]{LN}}]\label{lem:LN}
Let $T$ be a tree of order $m$ and let $A\subsetneq V(T)$ such that
$T-A$ is connected. Let $\psi$ be an embedding of $T[A]$ in a graph
$L$ and let $D=V(L)\setminus\psi(A)$. If $D\ne\emptyset$ and $\sum_{v\in D}d_L(v)>(m-2)|D|$, then $T$ has an embedding $f$ in $L$ such that
$f(V(T)\setminus A)\subseteq D$ and $f(x)\in D\cup\{\psi(x)\}$
for every $x\in A$.
\end{lemma}

\FloatBarrier
\section{Proof of Theorem~\ref{th:trees}}\label{sec:proof}

For any graph $H$ and $X,Y\subseteq V(H)$, we use the identity
\begin{equation}\label{eq:sub}
 \partial_H(X)+\partial_H(Y)-\partial_H(X\cap Y)-\partial_H(X\cup Y)
 =2e_H(X\setminus Y,Y\setminus X)\ge0.
\end{equation}

\begin{proof}[Proof of Theorem~\ref{th:trees}]
In (i), choose $v\in V(G)\setminus S$. In (ii), let $S=V(G)$ and
fix $v\in V(G)$. Let $S'=V(G)\setminus S$.
In (i), let $Q=\{u\in S:d_{S'}(u)>0\}$, so $|Q|\le e_G(S,S')=k$.
In (ii), let $Q=\{v\}$.

Let $\cT$ be the family of all copies of $T$ in $G[S\setminus Q]$.
Every $T_1\in\cT$ satisfies $v\notin V(T_1)$ and $e_G(V(T_1),S')=0$.

Let $s=|S|$. Each vertex of $S$ has degree at least $k+m$ and at most $s-1$
neighbors in $S$. Thus $k\ge\partial_G(S)\ge s(k+m-s+1)$.
If $s\le k+m$, then $s(k+m-s+1)=k+m+(s-1)(k+m-s)>k$, a contradiction.
Thus $s\ge k+m+1$. Since $e_G(S\setminus Q,S')=0$,
$\delta(G[S\setminus Q])\ge k+m-|Q|\ge m$.

Label the vertices of $T$ so that $t_i$ is a leaf of
$T[\{t_1,\ldots,t_i\}]$ for $2\le i\le m$. Such a labeling is obtained
by successively deleting leaves. Embed $t_1$ arbitrarily in $G[S\setminus Q]$.
For $i=2,\ldots,m$, let $t_j$ be the unique neighbor of $t_i$ among
$t_1,\ldots,t_{i-1}$. Map $t_i$ to an unused neighbor of the image of
$t_j$. There are at least $m-(i-2)>0$ such neighbors.
Hence $\cT\ne\emptyset$.

\Needspace{7\baselineskip}
For $1\le i\le k$ and a graph $H$ containing $v$, let
$B_i(H)=\{u\in V(H)\setminus\{v\}:\lambda_H(v,u)\ge i\}$
and $n_i(H)=|B_i(H)|$.
We compare the tuples $(n_k(H),\ldots,n_1(H))$ in \emph{lexicographic order}.
Here $(x_k,\ldots,x_1)>_{\mathrm{lex}}(y_k,\ldots,y_1)$
if and only if there exists $j\in\{1,\ldots,k\}$ such that $x_j>y_j$
and $x_i=y_i$ for all $j<i\le k$.

Choose $T_1\in\cT$ so that $(n_k(H_1),\ldots,n_1(H_1))$ is largest
in this order, where $H_1=G-V(T_1)$. Since $|S|\ge k+m+1$, we have
$|V(H_1)|\ge k+1$. Suppose to the contrary that $r=\lambda(H_1)<k$.

\begin{claim}\label{cl:cut}
There is a minimum cut $(F,F')$ of $H_1$ such that $F\subseteq S$,
$v\in F'$ and $\partial_{H_1}(X)\ge r+1$ for every
$\emptyset\ne X\subsetneq F$.
\end{claim}

\begin{proof}
Let $(C,C')$ be a minimum cut of $H_1$ with $v\in C'$. We show that
$\partial_{H_1}(C\cap S)=r$. If $S'=\emptyset$, then $C\cap S=C$.
Suppose that $S'\ne\emptyset$. Since $e_G(V(T_1),S')=0$,
$\partial_{H_1}(X)=\partial_G(X)\ge k$ for every
$\emptyset\ne X\subseteq S'$. Thus $C\cap S\ne\emptyset$ and
$\partial_{H_1}(S\setminus V(T_1))=\partial_G(S)=k$.
Applying~\eqref{eq:sub} to $C$ and $S\setminus V(T_1)$ gives
$\partial_{H_1}(C\cap S)+\partial_{H_1}(C'\cap S')\le r+k$.
Since $v\in C'\cap S'$, we have $\partial_{H_1}(C'\cap S')\ge k$.
Hence $\partial_{H_1}(C\cap S)=r$ (see Figure~\ref{fig:cuts}).

Choose a nonempty $F\subseteq C\cap S$ of minimum cardinality subject to
$\partial_{H_1}(F)=r$, and let $F'=V(H_1)\setminus F$.
Then $\partial_{H_1}(X)\ge r+1$ for every $\emptyset\ne X\subsetneq F$.
\end{proof}

Let $(F,F')$ be as in Claim~\ref{cl:cut}. Choose $Y\subseteq F'$ of minimum
cardinality subject to $v\in Y$ and $\partial_{H_1}(Y)=r$.
For any $L\subseteq F'$ with $v\in L$ and $\partial_{H_1}(L)=r$,
we have $v\in Y\cap L$ and $Y\cup L\subseteq F'$. By~\eqref{eq:sub},
$\partial_{H_1}(Y\cap L)+\partial_{H_1}(Y\cup L)\le 2r$.
Thus $\partial_{H_1}(Y\cap L)=r$ since both terms are at least $r$. By the minimality of~$Y$,
\begin{equation}\label{eq:Y}
 v\in L\subseteq F',\quad\partial_{H_1}(L)=r
 \quad\Longrightarrow\quad Y\subseteq L.
\end{equation}

\begin{figure}[htb]
\centering
\begin{tikzpicture}[diagram]
 \fill[black!10] (0,1.24) rectangle (3.3,2.48);
 \fill[black!10] (3.3,0) rectangle (6.6,1.24);
 \draw (0,0) rectangle (6.6,2.48) (3.3,0)--(3.3,2.48);
 \draw[bound] (0,1.24)--(6.6,1.24);
 \node at (1.65,2.83) {$S\setminus V(T_1)$};
 \node at (4.95,2.83) {$S'$};
 \node[left] at (0,1.86) {$C$};
 \node[left] at (0,.62) {$C'$};
 \node at (1.65,1.86) {$C\cap S$};
 \node at (4.57,.62) {$C'\cap S'$};
 \node[dot,label=right:$v$] at (5.77,.62) {};
 \begin{scope}[shift={(7.57,0)}]
  \draw (0,0) rectangle (6.55,2.48) (1.62,0)--(1.62,2.48);
  \node at (.81,2.83) {$F$};
  \node at (4.085,2.83) {$F'$};
  \draw[fill=black!6] (4.08,1.24) ellipse (2.14 and 1.02);
  \node at (2.55,1.24) {$L$};
  \draw[fill=black!16] (4.38,1.24) ellipse (1.32 and .64);
  \node at (3.83,1.24) {$Y$};
  \node[dot,label=right:$v$] at (4.79,1.24) {};
 \end{scope}
\end{tikzpicture}
\caption{The cuts $(C,C')$ and $(S\setminus V(T_1),S')$ in Claim~\ref{cl:cut}
(left) and $Y\subseteq L$ in~\eqref{eq:Y} (right).}
\label{fig:cuts}
\end{figure}
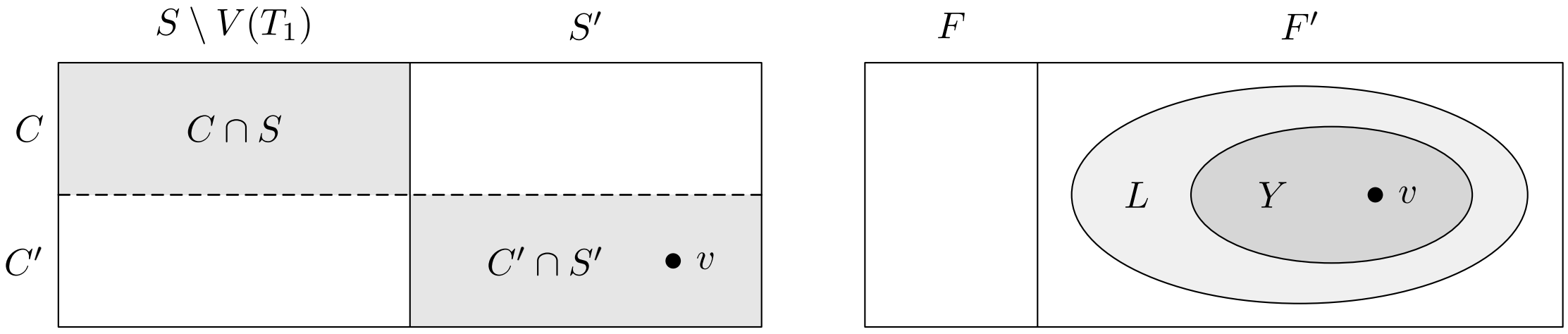

For $X\in\{F,Y\}$, we have $e_G(X,V(T_1))=\partial_G(X)-r\ge k-r>0$.
Choose $a'y\in E(G)$ with $a'\in V(T_1)$ and $y\in Y$.
Let $E_{H_1}(F,F')=\{x_iy_i:1\le i\le r\}$, where $x_i\in F$ and
$y_i\in F'$. These edges may share endpoints.
Let $q=r+1$ and $U=F\cup V(T_1)$. When $r=0$, we have
$E_{H_1}(F,F')=\emptyset$ and $q=1$.

\Needspace{7\baselineskip}
\begin{claim}\label{cl:fan}
Let $a\in V(T_1)$ with $d_F(a)>0$. For every $z\in F$, there are $q$
edge-disjoint paths in $G[F\cup\{a\}]$ from $z$ to
$x_1,\ldots,x_r,a$, respectively.
\end{claim}
\begin{proof}
Choose $x\in N_G(a)\cap F$. For the sequence $x_1,\ldots,x_r,x$ and
$X\subseteq F$, we have $\tau(X)=e_{H_1}(X,F')+|X\cap\{x\}|$,
since $e_{H_1}(X,F')=|\{i:1\le i\le r,\ x_i\in X\}|$.
For $\emptyset\ne X\subseteq F\setminus\{z\}$, apply Claim~\ref{cl:cut}
to the nonempty proper subset $F\setminus X$ of $F$. This gives
$r+1\le\partial_{H_1}(F\setminus X)=\partial_{G[F]}(X)+r-e_{H_1}(X,F')$.
Hence $\partial_{G[F]}(X)\ge e_{H_1}(X,F')+1\ge\tau(X)$.
Thus Lemma~\ref{lem:ends} gives $q$ edge-disjoint paths in $G[F]$ from $z$
to $x_1,\ldots,x_r,x$, respectively. Extending the last path by $xa$
proves the claim.
\end{proof}

\Needspace{13\baselineskip}
\begin{claim}\label{cl:comparison}
Let $z\in F$ and let $P_1,\ldots,P_q$ be edge-disjoint paths in $G[U]$
from $z$ to $x_1,\ldots,x_r,a'$, respectively. Then
$G[U\setminus\bigcup_{i=1}^q V(P_i)]$ contains no copy of $T$.
\end{claim}

\begin{proof}
Suppose that $G[U\setminus\bigcup_{i=1}^q V(P_i)]$ contains a copy
$T_2$ of $T$. In (i), every $u\in F\cap Q$ has a neighbor in $S'\subseteq F'$,
so $u=x_i$ for some $1\le i\le r$. In (ii), $F\cap Q=\emptyset$
since $v\in F'$. As $V(T_1)\cap Q=\emptyset$, we have
$U\cap Q\subseteq\{x_i:1\le i\le r\}\subseteq\bigcup_{i=1}^q V(P_i)$.
Thus $V(T_2)\subseteq S\setminus Q$ and $T_2\in\cT$.

Let $H_2=G-V(T_2)$. Since $V(T_2)\subseteq U=V(G)\setminus F'$,
we have $H_2[F']=H_1[F']$. Extend $P_i$ by $x_iy_i$ for
$1\le i\le r$ and $P_q$ by $a'y$. Denote the resulting paths by
$P_1',\ldots,P_q'$, respectively.
The added edges are distinct and join $U$ to $F'$. Thus
$P_1',\ldots,P_q'$ are edge-disjoint in $H_2$ and use no edge of $H_2[F']$.

Let $(X,X')$ be any cut of $H_2$ with $z\in X'$ and let $L=X\cap F'$
(see Figure~\ref{fig:comparison}). All edges in $E_{H_1}(L,F'\setminus L)$
cross $(X,X')$. Let $I=\{i:1\le i\le r,\ y_i\in L\}$.
Then $|I|=e_{H_1}(F,L)$. For each $i\in I$, choose
$e_i\in E(P_i')\cap E_{H_2}(X,X')$, which is possible since
$z\in X'$ and $y_i\in X$. If $y\in L$, also choose
$e_q\in E(P_q')\cap E_{H_2}(X,X')$. The chosen edges are distinct
and lie outside $E(H_2[F'])$. Hence
\begin{equation}\label{eq:cross}
 e_{H_2}(X,X')\ge e_{H_1}(L,F'\setminus L)+e_{H_1}(F,L)+|L\cap\{y\}|
 =\partial_{H_1}(L)+|L\cap\{y\}|.
\end{equation}
If $(X,X')$ separates $v$ and $u\in F'\setminus\{v\}$, so does
$(L,V(H_1)\setminus L)$ in $H_1$. By~\eqref{eq:cross},
\begin{equation}\label{eq:outside}
 \lambda_{H_2}(v,u)\ge\lambda_{H_1}(v,u)
 \qquad\text{for every }u\in F'\setminus\{v\}.
\end{equation}

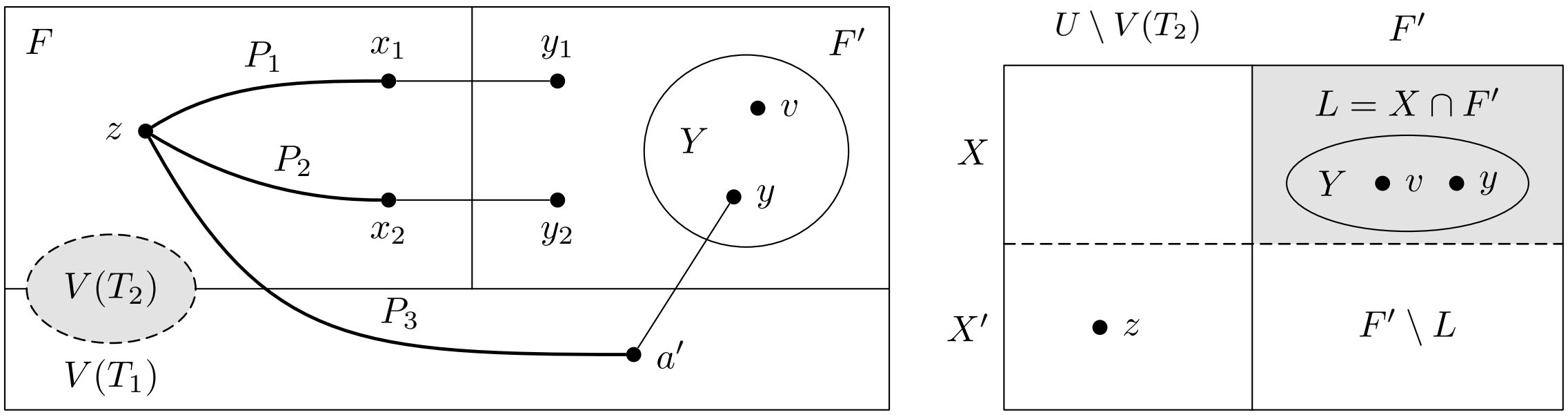
\begin{figure}[htb]
\centering
\begin{tikzpicture}[diagram]
 \draw (0,0) rectangle (8.48,3.86) (0,1.16)--(8.48,1.16)
    (4.48,1.16)--(4.48,3.86);
 \node at (.33,3.53) {$F$}; \node at (8.08,3.53) {$F'$};
 \node at (1.02,.31) {$V(T_1)$};
 \draw[bound,fill=black!11] (1.02,1.16) ellipse (.81 and .52);
 \node at (1.02,1.16) {$V(T_2)$};
 \draw[thin] (7.11,2.48) ellipse (.98 and .92);
 \node at (6.61,2.58) {$Y$};
 \node[dot,label=left:$z$] (z) at (1.35,2.67) {};
 \node[dot,label=above:$x_1$] (x1) at (3.68,3.15) {};
 \node[dot,label=below:$x_2$] (x2) at (3.68,2.01) {};
 \node[dot,label=above:$y_1$] (y1) at (5.3,3.15) {};
 \node[dot,label=below:$y_2$] (y2) at (5.3,2.01) {};
 \node[dot,label=right:$v$] at (7.22,2.89) {};
 \node[dot,label=right:$y$] (y) at (6.99,2.04) {};
 \node[dot,label=right:$a'$] (a) at (6.03,.53) {};
 \draw[route] (z) .. controls (2.08,3.13) and (2.8,3.15) ..
     node[pos=.51,above] {$P_1$} (x1);
 \draw[route] (z) .. controls (2.3,2.09) and (3.1,2.01) ..
     node[pos=.55,above] {$P_2$} (x2);
 \draw[route] (z) .. controls (2.47,.64) and (3.28,.53) ..
     node[pos=.66,above] {$P_3$} (a);
 \draw (x1)--(y1) (x2)--(y2) (a)--(y);
 \begin{scope}[shift={(9.58,0)}]
  \fill[black!11] (2.38,1.59) rectangle (5.36,3.3);
  \draw (0,0) rectangle (5.36,3.3) (2.38,0)--(2.38,3.3);
  \draw[bound] (0,1.59)--(5.36,1.59);
  \node at (1.19,3.67) {\footnotesize $U\setminus V(T_2)$};
  \node at (3.87,3.67) {$F'$};
  \node[left] at (0,2.47) {$X$};
  \node[left] at (0,.79) {$X'$};
  \node at (3.87,2.95) {$L=X\cap F'$};
  \draw (3.87,2.17) ellipse (1.16 and .46);
  \node at (3.15,2.17) {$Y$};
  \node[dot,label=right:$v$] at (3.63,2.17) {};
  \node[dot,label=right:$y$] at (4.34,2.17) {};
  \node[dot,label=right:$z$] at (.92,.79) {};
  \node at (3.87,.79) {$F'\setminus L$};
 \end{scope}
\end{tikzpicture}
\caption{The paths in $G[U]$ and the edges $x_1y_1,x_2y_2,a'y$ for $r=2$
(left). The cut $(X,X')$ of $H_2$ when $v\in X$ and
$\partial_{H_1}(L)=r$ (right).}
\label{fig:comparison}
\end{figure}

\noindent
If $v\in X$, then $v\in L$ and $\partial_{H_1}(L)\ge r$.
When $\partial_{H_1}(L)=r$, we have $y\in Y\subseteq L$ by~\eqref{eq:Y}.
Thus $\partial_{H_1}(L)+|L\cap\{y\}|\ge r+1$ whenever $v\in X$.
By~\eqref{eq:cross}, $\lambda_{H_2}(v,z)\ge r+1$.

Since $(F,F')$ is a minimum cut of $H_1$ with $v\in F'$,
$\lambda_{H_1}(v,u)=r$ for every $u\in F$. Thus for $r<i\le k$,
$B_i(H_1)\subseteq F'$ and hence $B_i(H_1)\subseteq B_i(H_2)$
by~\eqref{eq:outside}. Also $z\in B_{r+1}(H_2)\setminus B_{r+1}(H_1)$.
Thus $n_i(H_2)\ge n_i(H_1)$ for $r<i\le k$, with strict inequality
for $i=r+1$. The largest index at which the tuples differ is therefore
at least $r+1$, and $H_2$ has the larger entry there. This contradicts
the choice of $T_1$.
\end{proof}

Since $e_G(F,V(T_1))>0$, choose $a\in V(T_1)$ with $d_F(a)>0$
such that the distance from $a$ to $a'$ in $T_1$ is minimum. Let
$T_1'$ be the path from $a$ to $a'$ in $T_1$. If $a=a'$, then
$V(T_1')=\{a\}$. Every vertex of $V(T_1')\setminus\{a\}$ is closer
to $a'$ than $a$ is in $T_1$. By the choice of $a$,
\begin{equation}\label{eq:P}
 e_G(F,V(T_1')\setminus\{a\})=0.
\end{equation}

Let $J=G[F\cup\{a\}]$. By Claim~\ref{cl:fan}, we may choose $z\in F$
and $q$ edge-disjoint paths $P_1,\ldots,P_q$ in $J$ from $z$ to
$x_1,\ldots,x_r,a$, respectively. First minimize $|W|$, where
$W=\bigcup_{i=1}^q V(P_i)$, over all such choices of $z$ and the $q$ paths.
Among the choices attaining this minimum, minimize $\sum_{i=1}^q|E(P_i)|$.
Let $D=F\setminus W$,
$A=V(T_1)\setminus V(T_1')$ and $M=D\cup A$ (see Figure~\ref{fig:last}).

\begin{figure}[htb]
\centering
\begin{tikzpicture}[diagram]
 \fill[black!12] (0,0) rectangle (13.3,3.13);
 \draw[fill=white] (.32,.27) rectangle (6.34,2.26);
 \draw[fill=white] (6.99,.53) rectangle (12.95,1.99);
 \draw (0,0) rectangle (13.3,3.13) (6.66,0)--(6.66,3.13);
 \node at (3.33,3.48) {$F$};
 \node at (9.98,3.48) {$V(T_1)$};
 \node at (3.33,2.69) {$D=F\setminus W$};
 \node at (9.98,2.69) {$A=V(T_1)\setminus V(T_1')$};
 \node at (1.3,1.91) {$W\cap F$};
 \node at (10.03,1.66) {$V(T_1')$};
 \node[dot,label=left:$z$] (z) at (1.69,1.1) {};
 \node[dot,label=right:$x_1$] (x1) at (4.68,1.84) {};
 \node[dot,label=right:$x_2$] (x2) at (4.99,.59) {};
 \node[dot,label=below:$a$] (a) at (7.66,1.2) {};
 \node[dot,label=below:$a'$] (ap) at (12.16,1.2) {};
 \draw[route] (z) .. controls (2.8,1.8) and (3.59,1.84) ..
     node[pos=.56,above] {$P_1$} (x1);
 \draw[route] (z) .. controls (2.9,.55) and (3.56,.59) ..
     node[pos=.59,above] {$P_2$} (x2);
 \draw[route] (z)--node[pos=.73,above] {$P_3$} (a);
 \draw[route] (a)--(ap);
 \foreach \i in {8.8,9.91,11.03} \node[dot] at (\i,1.2) {};
\end{tikzpicture}
\caption{The shaded set $M$ in $U=F\cup V(T_1)$ for $r=2$ and $a\ne a'$.
The path $P_3$ ends at $a$ and is extended to $a'$ along $T_1'$.}
\label{fig:last}
\end{figure}
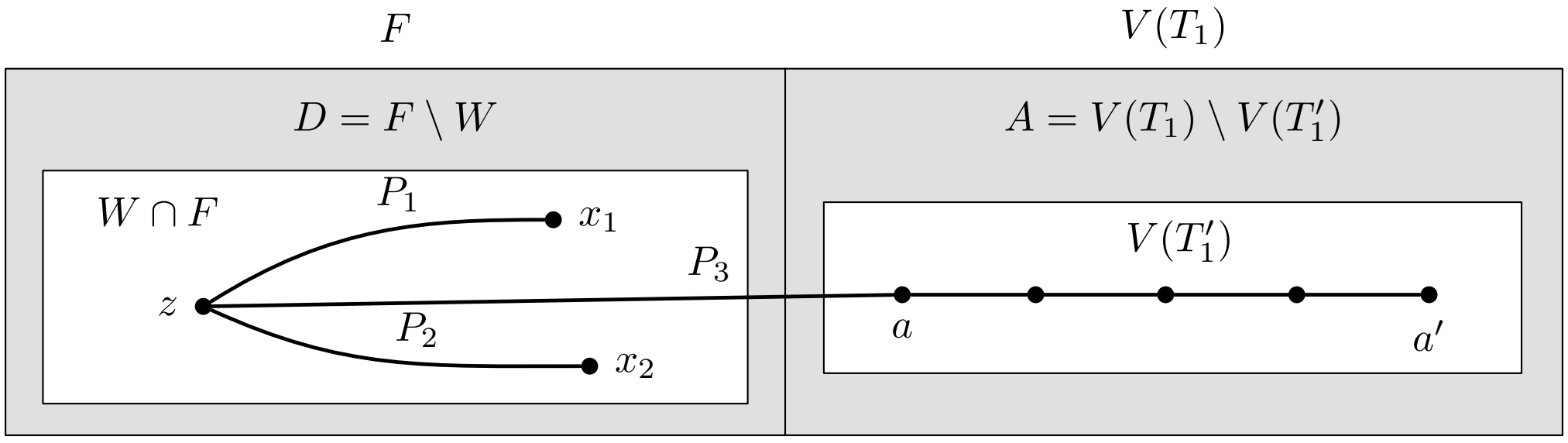

\Needspace{7\baselineskip}
We show that $D\ne\emptyset$. For every $w\in N_G(z)\cap W$,
there exists $i\in\{1,\ldots,q\}$ with $w\in V(P_i)$ and $P_i[z,w]=zw$.
Otherwise $zw\notin\bigcup_{i=1}^q E(P_i)$. Choose $j$ with
$w\in V(P_j)$. Replacing $P_j[z,w]$ by $zw$ decreases
$\sum_{i=1}^q|E(P_i)|$ without increasing $|W|$, a contradiction.
Since $a\ne z$, exactly $|\{i:1\le i\le r,\ x_i=z\}|=d_{F'}(z)$
of the paths have length zero. The remaining paths have distinct
first edges, so $d_W(z)=q-d_{F'}(z)$.
Since $W\cap V(T_1)=\{a\}$, $V(G)$ is the disjoint union of $D$, $W$,
$F'$ and $V(T_1)\setminus\{a\}$. Hence
$d_D(z)=d_G(z)-q-d_{V(T_1)\setminus\{a\}}(z)$.
Thus $d_D(z)\ge k+m-q-(m-1)=k-q+1\ge1$.

Let $u\in D$. Since every $x_i$ lies in $W$, we have $d_{F'}(u)=0$.
By~\eqref{eq:P}, $N_G(u)\subseteq M\cup W$. Since $|W|$ is minimum
over all choices of $z\in F$ and the paths in $J$, we may apply
Lemma~\ref{lem:paths} to obtain $d_W(u)=|N_J(u)\cap W|\le q+1$.
As $M\cap W=\emptyset$ and $q\le k$, it follows that
$d_{G[M]}(u)=d_G(u)-d_W(u)\ge k+m-(q+1)\ge m-1$.
Since $D\ne\emptyset$, we have $\sum_{u\in D}d_{G[M]}(u)>(m-2)|D|$.

Now $T_1-A=T_1'$ is connected. The identity map $\psi$ on $A$
embeds $T_1[A]$ in $G[M]$, and $M\setminus\psi(A)=D$.
By Lemma~\ref{lem:LN} applied to $T_1$ with $L=G[M]$,
there is a copy $T_2$ of $T$ in $G[M]$.

Let $P_q^*$ be the path obtained by extending $P_q$ along $T_1'$
from $a$ to $a'$, with $P_q^*=P_q$ if $a=a'$. Since
$V(T_1')\cap V(J)=\{a\}$, the paths $P_1,\ldots,P_r,P_q^*$ are
edge-disjoint and $\bigcup_{i=1}^r V(P_i)\cup V(P_q^*)=W\cup V(T_1')$.
As $M=U\setminus(W\cup V(T_1'))$, the copy $T_2$ contradicts
Claim~\ref{cl:comparison}. Hence $\lambda(G-V(T_1))\ge k$.
By the definition of $\cT$, the tree $T_1$ satisfies the conclusion in each case.
\end{proof}

\FloatBarrier
\medskip
\noindent\textbf{Use of generative AI.}
The author used ChatGPT (OpenAI) to examine proof arguments, develop
computational checks and revise the exposition.

\Needspace{17\baselineskip}


\begin{thebibliography}{99}
\renewcommand{\baselinestretch}{1}\small
\setlength{\itemsep}{2pt}
\raggedright

\bibitem{BM} J.~A. Bondy, U.~S.~R. Murty, \href{https://doi.org/10.1007/978-1-84628-970-5}{\textit{Graph Theory}},
Graduate Texts in Mathematics, vol.~244, Springer, London, 2008.

\bibitem{DT} A.~A. Diwan, N.~P. Tholiya, \href{https://doi.org/10.1016/j.disc.2009.03.037}{Non-separating trees in connected graphs}, \textit{Discrete Math.} \textbf{309} (2009), 5235--5237.

\bibitem{H} T. Hasunuma, Mader's conjecture and its variants for cographs,
\href{https://arxiv.org/abs/2511.12499}{\mbox{arXiv:2511.12499}}, 2025.

\bibitem{LN} Q. Liu, B. Ning, Mader's conjecture on connectivity-keeping
trees, \href{https://arxiv.org/abs/2612.25870}{\mbox{arXiv:2612.25870}}, 2026.

\bibitem{Mader} W. Mader, \href{https://doi.org/10.1016/0095-8956(86)90073-0}{Kritisch $n$-fach kantenzusammenh\"angende Graphen},
\textit{J. Combin. Theory Ser. B} \textbf{40} (1986), 152--158.

\bibitem{Mader10} W. Mader, \href{https://doi.org/10.1002/jgt.20465}{Connectivity
keeping paths in $k$-connected graphs}, \textit{J. Graph Theory}
\textbf{65} (2010), 61--69.

\bibitem{TT} Z. Teng, Y. Tian, Edge-connectivity keeping edges and trees in
$k$-edge-connected graphs, \href{https://arxiv.org/abs/2612.24859}{\mbox{arXiv:2612.24859}}, 2026.

\end{thebibliography}
\end{document}